\documentclass[11pt]{article}
\usepackage{authblk}

\usepackage[utf8]{inputenc}
\usepackage[T1]{fontenc}
\usepackage{mathpazo}

\RequirePackage[english]{babel}

\RequirePackage[a4paper,margin=2.5cm]{geometry}
\RequirePackage{parskip}

\makeatletter
\def\@fnsymbol#1{\ensuremath{\ifcase#1\or *\or \dagger\or \ddagger\or \mathsection\or \|\or **\or \dagger\dagger \or \ddagger\ddagger \else\@ctrerr\fi}}
\makeatother

\usepackage{xcolor}
\definecolor{cblue}{RGB}{0,70,140}
\definecolor{cgreen}{RGB}{100,140,0}
\definecolor{cred}{RGB}{190,10,50}

\usepackage[shortlabels]{enumitem}
\setlist{itemsep=0ex,topsep=0ex,parsep=0.4ex}

\usepackage{amsmath,amsfonts,amssymb,amsthm,mathtools,thmtools,thm-restate,bbm,centernot}

\usepackage[hyphens]{url} 
\usepackage[hidelinks,colorlinks,pagebackref]{hyperref} 
\hypersetup{citecolor=cgreen,linkcolor=cblue,urlcolor=cblue}
\usepackage[capitalise,nameinlink,noabbrev,compress]{cleveref} 

\renewcommand*{\backref}[1]{}
\renewcommand*{\backrefalt}[4]{
	\ifcase #1 Not cited.%
	\or $\uparrow$#2%
	\else $\uparrow$#2%
	\fi%
}

\let\oldbibliography\bibliography
\renewcommand{\bibliography}[1]{
  {

    \hypersetup{linkcolor=cred}
    \bibliographystyle{bibstyle}
    \oldbibliography{#1}
  }
}

\theoremstyle{plain}



\def\cro{{\mbox {\sc cr}}}
\def\ocr{{\mbox {\sc ocr}}}
\def\pcr{{\mbox {\sc pcr}}}

\title{Improvement of the Crossing Lemma for independent crossings}

\author{N\'ora Alm\'asi\thanks{Supported by National Research, Development and Innovation Office, NKFIH ADVANCED-152590. Email:~\href{mailto:almasi.nora@cs.bme.hu}{\tt almasi.nora@cs.bme.hu}.} }
\author{G\'eza T\'oth\thanks{Supported by National Research, Development and Innovation Office, NKFIH
ADVANCED-152590 and ERC Advanced Grant “GeoScape" 882971. Email:~\href{mailto:geza@renyi.hu}{\tt geza@renyi.hu}.}}
\affil{HUN-REN Alfr\'ed R\'enyi Institute of Mathematics,
Budapest, Hungary}
\affil{Department of Computer Science and Information Theory \\
Budapest University of Technology and Economics, Budapest, Hungary}

\begin{document}

\maketitle

 \begin{abstract}
The crossing number $\cro(G)$ of a graph $G$ is the minimum number of edge crossings over all drawings in the plane.
According to the Crossing Lemma, if a graph $G$ has $n$ vertices and $m\ge 4.5n$ edges, then its crossing number satisfies $\cro(G)\ge \frac{1}{60.75}\frac{m^3}{n^2}$. 
This holds also for the independent crossing number $\cro_-(G)$, 
where only crossings of independent edges are counted, and also for other variants. 
The constant $\frac{1}{60.75}$ has been improved several times for the ordinary crossing number. However, no improvement 
was known for several other variants, including the independent crossing number, until the very recent report of Uyar \cite{U26}. 
Based on his argument, we give a very short argument with a further improvement.
The proof works for all versions of the pair-crossing number and the odd-crossing number.
We also give a slightly longer argument with an even better constant.
\end{abstract}

\section{The classical Crossing Lemma}

In this report all graphs are simple, that is, they contain neither loops nor parallel edges.
In a  {\em drawing} 
of a graph, vertices are represented by distinct points in the plane, 
edges are represented by simple curves connecting the corresponding points.
These points and curves are also called vertices and edges, respectively. 
In a drawing, the interior of an edge does not contain a vertex, 
and no three edges cross at a common point.

The {\em crossing number} $\cro(G)$ of a graph $G$ is the minimum number of edge crossings (or crossing points)
over all drawings of $G$. 
The classical Crossing Lemma was proved  by Ajtai, Chv\'atal, Newborn, Szemer\'edi \cite{ACNS82} and by Leighton \cite{L83}. 

\medskip

\noindent {\bf Crossing Lemma} {\em If a simple graph $G$ of $n$ vertices has $m\ge 4.5n$
edges, then $\cro(G)\ge \frac{1}{60.75}\frac{m^3}{n^2}$.}

\medskip


The simplest and nicest proof is due to Chazelle, Sharir and Welzl and it is presented in 
{\em Proofs from the BOOK} \cite{AZ99} (in a slightly different version). 

\medskip

\noindent {\bf Proof of the Crossing Lemma.} 
Take a drawing of a graph $H$ with $\cro(H)$ crossings. 
Deleting one edge at each crossing leaves a planar graph, so $\cro(H)\ge m-(3n-6) > m - 3n$ holds for any graph $H$. 
Now take a drawing of $G$ with $X=\cro(G)$ crossings. 
Observe that no two adjacent edges cross, since otherwise we could reduce the number of crossings by exchanging their initial segments up to a common crossing.  
Take the induced drawing $G_p$ of $G$ by including each vertex independently with probability $p$ 
(to be chosen later). Let $n_p, m_p$ and $X_p$ count the number of vertices, edges and crossings in $G_p$.
A vertex (resp. edge, crossing) survives with probability 
$p$ (resp. $p^2$, $p^4$).
Apply the above linear bound for $G_p$ and take expectations. We obtain that
$$ 0 \leq \mathbb{E}(X_p-m_p+3n_p) = p^4 X - p^2 m + 3 pn. $$
For $p=\frac{9n}{2m}$ this gives $\cro(G)=X \geq \frac{m^3}{60.75n^2}$ for $m \geq 9n/2.\hfill\square$

The bound is asymptotically tight 
\cite{PRTT06}, \cite{CSSW20} and the constant has been improved in five steps \cite{PT97}, \cite{PRTT06}, \cite{A19}, \cite{BK26}, the best bound is due to Büngener et al. \cite{BFKP26}, namely  $\cro(G)\ge \frac{1}{27.3}\frac{m^3}{n^2}$, when $m\ge 7.39n$.

\medskip

Several variants of the crossing number are defined and studied 
 \cite{S12}, \cite{S18}, 
the most extensively studied are the {\em pair-crossing number} $\pcr(G)$, i.e.,  the minimum number of pairs of crossing edges over all drawings of $G$, and the {\em odd-crossing number} $\ocr(G)$, i.e., the minimum number of pairs of edges that cross an odd number of times, over all drawings of $G$.
Clearly, for every graph $G$, 
$\ocr(G)\le\pcr(G)\le\cro(G)$.


Pach and T\'oth 
\cite{PT00b} introduced some further variants in order to study the role of crossings between adjacent edges.
For each of $\cro$, $\pcr$, $\ocr$, they introduced three counting rules:

\noindent {\bf Rule $+$:} Only those drawings are considered where adjacent edges cannot cross.

\noindent {\bf Rule $0$:} Adjacent edges can cross, and their crossings are counted as well.

\noindent {\bf Rule $-$:} Adjacent edges can cross, and their crossings are not counted.


This gives nine different crossing numbers.
However, it is easy to see that
$\cro_{+}=\cro$ \cite{PT00b}.
On the other hand,  
regarding $\ocr_+$, it seems more natural to assume that adjacent edges cross an {\em even number of times} than
to assume that they do not cross at all.
Therefore, in \cite{KT23} $\ocr_{*}(G)$ was introduced as 
the minimum number of odd-crossing pairs of edges over all drawings of $G$
where adjacent edges cross an even number of times \cite{KT23}. 
So, we have nine versions, see Table 1, taken from \cite{KT23}. 
It follows directly from their definitions 
that values do not decrease if we move to the right or up.

\smallskip

{\scriptsize

\setlength{\unitlength}{1cm}
\begin{picture}(10, 3.5)
\put(3.5, 0.2){

\begin{picture}(9.5, 3)

\put(0, 0){\line(1, 0){8.5}}
\put(0, 1){\line(1, 0){8.5}}
\put(0, 2){\line(1, 0){6.5}}
\put(0, 3){\line(1, 0){8.5}}


\put(0, 0){\line(0, 1){3}}
\put(1.5, 0){\line(0, 1){3}}
\put(4.5, 0){\line(0, 1){3}}
\put(6.5, 0){\line(0, 1){3}}
\put(8.5, 0){\line(0, 1){3}}

\put(0.2, 0.3){Rule {--}}
\put(0.2, 1.3){Rule 0}
\put(0.2, 2.3){Rule +}


\put(7.1, 1.9){$\cro(G)$}
\put(7.1, 0.4){$\cro_{-}(G)$}

\put(4.6, 2.4){$\pcr_{+}(G)$}
\put(4.6, 1.4){$\pcr(G)$}
\put(4.6, 0.4){$\pcr_{-}(G)$}

\put(1.6, 2.4){$\ocr_{*}(G)\le \ocr_{+}(G)$}
\put(1.6, 1.4){$\ocr(G)$}
\put(1.6, 0.4){$\ocr_{-}(G)$}

\end{picture}}
\end{picture}

\medskip
}
\centerline{{\bf Table 1.} Nine versions of the crossing number.}

\medskip

Interestingly, the above proof of the Crossing Lemma by 
Chazelle, Sharir and Welzl \cite{AZ99} can be extended for all of these versions \cite{PT00a}, \cite{T26}
of the crossing numbers, but the improvements cannot.
There  are some separate improvements 
for $\pcr_+$ \cite{AS14} and for $\ocr_+$  \cite{KT23}, \cite{AT26}.
For all other variants, the constant $\frac{1}{60.75}$ was the best.


In a recent AI-assisted report, Uyar~\cite{U26} obtained the constant $1/54$ for all nine variants when $m\geq 6n$ by a particularly short and beautiful 
argument. More technical and computational arguments in the same report claim
even better constants for several variants. In this 
note we obtain a better constant for all variants with a short and clear argument.
Our proof builds on and extends the simple argument in \cite{U26}. 
In the next section, we recall Uyar's proof of the $1/54$ bound and then show how a simple modification improves the constant to $1/46.8$.
Finally, we further improve the constant to $1/35$ by a slightly longer argument. 

In each of the proofs, we need the Strong Hanani-Tutte theorem \cite{PSS10, C34, T70}.

\smallskip

\noindent {\bf Strong Hanani-Tutte theorem.}
{\em If a graph $G$ can be  drawn in the plane such that every pair of independent edges cross an even number of times, then it is planar.}

\section{Two very simple improvements}

It suffices to prove the improvements for $\ocr_-(G)$, since all others in Table 1 are greater than or equal.
We call two edges \emph{independent} if they have no common endpoint.
Two edges form an \emph{odd pair} if they are \emph{independent} and they 
cross an \emph{odd} number of times.
We also refer to the two edges of an odd pair as \emph{odd partners}.
The following theorem and its proof appear in Uyar's report~\cite[Section~3.1]{U26}. 
We include the nice argument for completeness.

\noindent {\bf Theorem 1 (Uyar)} {\em If a simple graph $G$ of $n$ vertices has $m\ge 6n$ edges, then $\ocr_{-}(G)\ge \frac{1}{54}\frac{m^3}{n^2}$.}

\noindent {\bf Proof.}  Take a drawing of a graph $H$ with $X =\ocr_{-}(H)$ odd pairs. 
Color each vertex independently red or blue with equal probability.
Keep only the edges whose endpoints have different colors. 
We get a subgraph $H'$ with $m'$ edges and $X'$ odd pairs. 
Each edge survives with probability $1/2$ and each odd pair survives with probability $1/4$, so 
$\mathbb{E}(m')=m/2$ and $\mathbb{E}(X')=X/4$.
Delete an edge from each odd pair. By the strong
Hanani--Tutte theorem (see, e.g.,~\cite{FKP17}), the resulting graph is planar. It is also bipartite,
so it has at most $2n-4$ edges. Therefore, $m'-X'\le 2n-4$. Taking expectations, we obtain 
$$ 2n-4\ge \frac m2-\frac X4,\qquad X\ge 2m-8(n-2) > 2m-8n.$$
Now take a drawing of $G$ with $\ocr_{-}(G)$ odd pairs.   
Apply the above stronger linear bound for the random induced subgraph $G_p$ just like 
in the previous 
proof of the Crossing Lemma and take expectations, we obtain that 
$p^4X\ge 2p^2m-8pn$. Choosing $p=6n/m$ yields the desired bound. \hfill$\square$

In this  proof we may have overestimated the number of edges that need to be deleted, 
since a single edge may belong to several odd pairs. 
We show that taking this into account improves the constant from $1/54$ to $1/48$.
By strengthening the condition $m \ge 6n$ to $m \ge \frac{72}{11}n$, the exact same argument leads to the constant of $1/46.738$.

\noindent {\bf Theorem 2.} {\em Let $G$ be a simple graph with $n$ vertices and $m\geq \frac{72}{11}n$ edges. Then $\ocr_{-}(G)\ge \frac{1}{46.738}\frac{m^3}{n^2}$.}

\noindent {\bf Proof.} 
Fix a drawing of a graph $H$ with $X = \ocr_{-}(H)$ 
odd pairs. We show that $ X\ge \frac{11}{4}m-12n.$

We can  assume that every edge has at most two odd partners in $H$. Indeed, deleting an edge with at least three odd partners decreases $X$ by at least three and the right-hand side by only $11/4$ and we can proceed by induction.

Take a random cut just like in the previous proof; color 
each vertex independently red or blue with equal probability and 
keep only the edges whose endpoints have different colors. 
Choose a uniform random ordering of the edges of $H$. 
For each odd pair of $H$, if both of them are in the cut, then 
the later one is discarded. Again by the strong Hanani--Tutte theorem, the resulting graph is planar and bipartite, so it has at most $2n-4$ edges.

For each edge $e\in H$, let $d_e\in\{0,1,2\}$ denote the number of its odd partners in $H$. 
We show that $e$ survives with probability at least $(11-2d_e)/24$.
Suppose that $e$ has no odd partners in $H$. Then $e$ survives this procedure with probability $1/2>11/24$.
If $e$ has one odd partner, $e'$ then they are in the cut independently with probability $1/2$. If both of them are in the cut, then $e$ is discarded with probability $1/2$. So $e$ survives this procedure with probability $3/8=(11-2)/24$.
Finally, if $e$ has two odd partners, $e'$ and $e''$, then each of them is in the random cut with probability $1/2$. And if $e$ is in the cut, it has to precede its partners in the cut, in the random order.
This implies that $e$ survives this procedure with probability $7/24=(11-4)/24$.

Let $H'$ be the resulting graph with $m'$ edges. 
Since $\sum_{e\in H} d_e = 2X$, linearity of expectation gives
$$ 2n-4\ge \mathbb{E}(m') = \sum_e \mathbb{P}(e \text{ survives})
 \ge \frac{11m-4X}{24}.$$
This gives $ X\ge \frac{11}{4}m-12(n-2) \ge \frac{11}{4}m-12n.$ 
 
Now take a drawing of $G$ with $\ocr_{-}(G)$ odd pairs.   
Apply the above stronger linear bound for the random induced subgraph $G_p$ just like in the previous proofs and take expectations; we obtain that $p^4X\ge  \frac{11}{4}p^2m-12pn$. 
Choosing $p=\frac{72n}{11m}$ yields $X \ge \frac{m^3}{46.738n^2}.
 \hfill\square$

\section{A crossing lemma with constant \texorpdfstring{$1/35$}{1/35}}

In this section, we use the following ideas to improve the constant of Theorem~2.
First, we make the red-blue coloring unbalanced. In particular, we use a small blue class, chosen so that a red vertex has six blue neighbors on average.
Then we order the red vertices instead of the edges. From each odd pair in the cut, we delete the edge with the later red endpoint. Hence, early red vertices may retain a higher degree.
Finally, we delete red vertices of degree at most two before applying the planar edge bound.

\medskip
\noindent {\bf Theorem 3.} {\em Let $G$ be a simple graph with $n\ge1$
vertices and $m$ edges. Then
$$
 \ocr_-(G)\ge\frac{m^3}{36n^2}\quad\text{if }m\ge35n,\qquad
 \ocr_-(G)\ge\frac{m^3}{35n^2}\quad\text{if }m\ge77n.
$$}

Before proving the theorem, we establish the following lemma.
Write $x_+=\max\{x,0\}$ and put $c=63/80$. 

\medskip
\noindent {\bf Lemma 4.} {\em Let $S_1,\ldots,S_k$ be finite sets, where $k\ge3$, and put $b=\sum_{j=1}^k|S_j|$. Order the elements of their union and one extra element $v$ uniformly at random. 
Call $S_j$ \emph{unseen} if all its elements come after $v$. If $Z$ is the number of unseen sets, then
$$ \mathbb E(Z-2)_+\ge\frac{(k-2)^2}{k-2+b/c}.$$}
\noindent {\bf Proof.}
We may assume that the sets are disjoint. Indeed, if $x$ belongs to several sets, replace it in one of them by a new element $y$. 
Take a uniform random order of the enlarged ground set, with each element appearing exactly once. 
Deleting $y$ from this random order gives a 
uniform random order of the original ground set.
Now pair the orders on the enlarged set that differ only by interchanging $x$ and $y$.
If the replacement operation affects the value of $Z$, then the order with $x$ later loses one unseen set and the other gains one. Since the former originally had more unseen sets, the sum of the two values of $(Z-2)_+$ cannot increase. Repeating this step makes the sets disjoint.

Read the order up to $v$, crossing off each set when we first meet one of its elements.
For $3\le i\le k$ we claim that $\mathbb P(Z<i)\le \frac{ib}{k}\,\mathbb P(Z=i).$
Indeed, if $Z<i$, interchange $v$ with the element that reduced the number of remaining sets from $i$ to $i-1$.
Now exactly $i$ sets are unseen.
Conversely, take an order with $Z=i$ and interchange $v$ with any element $x$ of an unseen set.
Now $x$ appears precisely when $i$ sets remain and reduces their number to $i-1$.
Thus each order with $Z=i$ is obtained once for each element of its unseen sets.
Let $T=\sum_{j:\,S_j\text{ is unseen}} |S_j|$ be the total size of the unseen sets.
Since all orders are equally likely, whenever $\mathbb P(Z=i)>0$ we obtain
$$  {\mathbb P(Z<i)=\mathbb P(Z=i)\,\mathbb E(T\mid Z=i)}.$$
Among orders with $Z=i$, a smaller set is at least as likely to be unseen as a larger one. Indeed, pair each element of the smaller
set with a distinct element of the larger one. Fix this pairing in advance, independently of the random order.
If the larger set is unseen but the smaller one is not, simultaneously interchange the two elements in each pair.
This reverses the roles of the two sets without changing $Z$.
Since this operation is reversible, smaller sets occur among the unseen sets at least as often as larger ones. Hence the average size of an unseen set is at most the average size of all sets, namely $b/k$. Thus the $i$ unseen sets contain at most $ib/k$ elements on average, proving the claim.

Multiplying the claim by $(i-2)/i$ and summing gives
$$  \sum_{i=3}^k\frac{i-2}{i}\,\mathbb P(Z<i)
  \le\frac bk\sum_{i=3}^k(i-2)\,\mathbb P(Z=i)=\frac bk \mathbb{E}(Z-2)_+.$$
To estimate the left-hand side, consider the decreasing list $\frac{k-2}{k},\frac{k-3}{k-1},\ldots,\frac13.$
For each order, keep the terms $\frac{i-2}{i}$ with $i>Z$.
Since each term is kept with probability $\mathbb P(Z<i)$, the expected sum of the kept terms is precisely the left-hand side.

We discard the last $(Z-2)_+$ out of the $k-2$ terms, so on average we keep $k-2-\mathbb E(Z-2)_+$ terms. Since we always discard the smallest terms, the average of the remaining terms is at least the average of the whole list.

We first show that the average of the whole list satisfies the lower bound 
$\frac{1}{k-2}\sum_{i=3}^k\frac{i-2}{i} \ge \frac{c(k-2)}{k}.$
Indeed, multiplying by $k-2$ and taking the difference of the two sides yields zero at $k=6$. This is the minimum, since the increment of the difference is negative for $3\le k\le5$ and positive thereafter.

Since we always keep the largest terms, their sum is at least their number times the average of the whole list. This holds for every order, so taking expectations and using our earlier upper bound on the expected sum gives
$$  \frac{c(k-2)}k\bigl(k-2-\mathbb E(Z-2)_+\bigr)
    \le \sum_{i=3}^k\frac{i-2}{i}\mathbb P(Z<i)
    \le \frac bk\mathbb E(Z-2)_+, $$
which, after rearranging, proves the lemma. \hfill$\square$

\noindent {\bf Proof of Theorem 3.}
Assume $m\ge35n$ and fix a drawing of $G$ with $X=\ocr_-(G)$ odd pairs. 
Color each vertex independently blue with probability $p=3n/m$ and red with probability $q=1-p$. 
Keep only the edges joining vertices of different colors.
Fix the coloring and order the red vertices uniformly at random.
For each odd pair in the cut mark the edge whose red endpoint comes later. Delete all marked edges. No odd pair remains, so the resulting graph is planar by the strong Hanani--Tutte theorem.

Consider a red vertex $v$ of degree $k$ in the cut, with incident edges $e_1,\ldots,e_k$. 
Let $b$ count the odd pairs in the cut involving $v$.
For each $i$, let $S_i$ be the set of red endpoints of the odd partners of $e_i$ in the cut. Then $v\notin S_i$ and $\sum_i |S_i|\le b$.

The edge $e_i$ survives precisely when all vertices of $S_i$ follow $v$, that is, when $S_i$ is unseen. Thus the degree $Z$ of $v$ after the deletions is the number of unseen sets. 
Since the relative order of $v$ and the vertices in these sets is uniform, Lemma~4 gives, for $k\ge3$, 
$$  (k-2+b/c)\,\mathbb E(Z-2)_+\ge (k-2)^2,$$
where the expectation is over the order of the red vertices.

To obtain a linear bound that we can sum over the red vertices, fix $t \ge 1$.  
By the arithmetic--geometric mean inequality,
$$  t^2\mathbb E(Z-2)_+ + (k-2+b/c)
  \ge 2t\sqrt{\mathbb E(Z-2)_+ \cdot (k-2+b/c)}
  \ge 2t(k-2).$$
Rearranging gives $  (2t-1)(k-2)\le t^2\mathbb E(Z-2)_+ + b/c.$
This also holds for $k\le2$, since the left-hand side is then nonpositive.

Let $R,B$ denote the numbers of red and blue vertices, and $m',X'$ the numbers of edges and odd pairs in the cut before the deletions.
When we sum over all red vertices, the degrees $k$ sum to $m'$ and the $b$'s sum to $2X'$, since each odd pair has two red endpoints.

For every order, the sum of $(Z-2)_+$ is at most $2B$. Indeed, only red vertices
of degree at least three contribute to this sum. If there are $r$ such vertices, the edges incident to them form a planar bipartite graph on at most $r+B$ vertices. Hence their degrees sum to at most $2(r+B)$, giving the desired bound of $2(r+B)-2r=2B$.

The same bound holds in expectation over the order. Thus, for every coloring,
$    (2t-1)(m'-2R)\le 2t^2B+\frac{2X'}c.$

Each edge belongs to the cut with probability $2pq$, and each odd pair with probability $(2pq)^2$, since its four endpoints are distinct. Taking expectations over the coloring gives
$$   (2t-1)\underbrace{(2pqm-2qn)}_{4qn}
 \le 2pnt^2+\frac{2(2pq)^2}{c}X. $$

The best lower bound on $X$ is obtained by choosing $t=2q/p>1$.
This gives
$$ X\ge \frac{cn}{p^3}\left(1-\frac{p}{2q}\right)
   =\frac7{240}\left(1-\frac{3n}{2(m-3n)}\right)
     \frac{m^3}{n^2}.$$

The coefficient increases with $m/n$, and its values at $m=35n$ and $m=77n$ slightly exceed $1/36$ and $1/35$, respectively. \hfill$\square$

\noindent {\bf Remark.}
ChatGPT claims that using degree-dependent weights and counting distinct red endpoints of odd partners improves the constant in Theorem~3 to $1/33$ for $m\ge80n$ and to $1/32$ for $m\ge1250n$.
We have not verified the computer-assisted proof and mention these claims for completeness.

\noindent {\bf Acknowledgment.} 
We found the proofs of Theorems~2 and 3 with the assistance of OpenAI's GPT-6.3 Astra.


\end{document}